\documentclass[11pt]{amsart}

\usepackage{amsfonts,amssymb}
\usepackage{amsmath,amsthm}
\usepackage[largesc]{newpxtext}
\usepackage{newpxmath}
\usepackage{microtype}

\usepackage[plainpages=false]{hyperref}
\usepackage{graphicx}
\usepackage{color}

\newtheorem{theorem}{Theorem}[section]

\newtheorem{lemma}[theorem]{Lemma}
\newtheorem{proposition}[theorem]{Proposition}

\theoremstyle{definition}

\numberwithin{equation}{section}

\DeclareMathOperator{\INT}{int}

\newcommand{\R}{\mathbb{R}}

\newcommand{\dd}{\mathop{}\!\mathrm{d}}

\newcommand{\pd}{\partial}

\newcommand{\one}{\mathbf{1}}

\DeclareMathOperator{\tr}{tr}
\DeclareMathOperator{\cof}{cof}
\DeclareMathOperator{\diag}{diag}
\DeclareMathOperator{\supp}{supp}

\newcommand{\loc}{\mathrm{loc}}
\newcommand{\D}{\mathcal D}

\allowdisplaybreaks[1]

\begin{document}

\title{Sharp interior $W^{2,p}$ estimates for the Monge-Amp\`ere equation}

\author{Jiakun Liu}
\address{School of Mathematics and Statistics, The University of Sydney, Camperdown, NSW 2006,
Australia}
\email{jiakun.liu@sydney.edu.au}

\author{Jian Lu}
\address{School of Mathematics and Statistics, Nanjing University of Science and Technology, 
  Nanjing 210094, China}
\email{lj-tshu04@163.com}

\thanks{The author Liu was supported by 
	the Australian Research Council through grants FT220100368 and DP230100499.
	The author Lu was supported by
	Natural Science Foundation of China (12671241), and by
	Fundamental Research Funds for Central Universities (30926WZCT202601009).
}

\date{}

\subjclass[2020]{35J96, 35B65, 26B25}

\keywords{Monge-Amp\`ere equation, 
	Hessian integrability, 
	Alexandrov solutions,
	partial Legendre transform, 
obstacle problem}

\begin{abstract}
Let $u$ be a strictly convex Alexandrov solution of the Monge-Amp\`ere
equation $\det D^2u=f$ in an open convex set $\Omega\subset\R^n$,
$n\ge2$. Assume that $\lambda\le f\le\lambda^{-1}$ for some
$\lambda\in(0,1)$. We prove that the distributional Hessian $D^2u$
belongs locally to weak $L^{p^*}$, where $p^*=(1+\lambda)/(1-\lambda)$.
In particular, $u\in W^{2,p}_{\loc}(\Omega)$ for every $1\le p<p^*$.
Both the exponent $p^*$ and the weak $L^{p^*}$ integrability of
$D^2u$ are sharp.
\end{abstract}

\maketitle

\section{Introduction}

Let $\Omega$ be an open convex subset of $\R^n$ with $n\geq2$,
$u:\Omega\to\R$ be a strictly convex function satisfying
\begin{equation}\label{eq:1}
 \lambda\le\det D^2u\le\lambda^{-1}
 \quad\text{ in }\Omega
\end{equation}
for some $\lambda\in(0,1)$ in the Alexandrov sense.

We denote by $f$ the density of the Alexandrov measure of $u$.
In this paper we determine the optimal range of $p$ for which
\eqref{eq:1} and strict convexity imply $u\in W^{2,p}_{\loc}(\Omega)$.
More precisely, let $p_n^*(\lambda)$ be the supremum of all $q$ for
which this implication holds for every $1\le p<q$. We shall prove
that $p_n^*(\lambda)$ is independent of $n$ and that $D^2u$ belongs
locally to weak $L^{p_n^*(\lambda)}$.

For each $p>1$, Caffarelli \cite{CafW} proved interior $W^{2,p}$
estimates provided $\|f-1\|_{L^\infty(\Omega)}$ is sufficiently small
depending on $n$ and $p$. In particular, if $f$ is continuous, then
$u\in W^{2,p}_{\loc}(\Omega)$ for every $1\le p<\infty$. For another
proof of these estimates, see Liu and Wang \cite[Section~4]{LW}.
For a class of nonquadratic costs $c$, Liu, Trudinger and Wang
\cite[Theorems~1.2 and 7.1]{LTW} obtained analogous interior $W^{2,p}$
estimates for optimal transport potentials when the target domain is
$c^*$-convex with respect to the source domain.
Under the natural boundary condition $\nabla u(\Omega)=\Omega^*$,
Chen, Liu and Wang \cite[Theorem~1.2]{CLW} obtained the corresponding
global $W^{2,p}$ estimate when $f\in C(\overline\Omega)$ is positive
and $\Omega$ and $\Omega^*$ are bounded convex domains with $C^{1,1}$
boundaries.

For each $p>1$, Wang \cite{Wang} constructed
a planar solution $u\notin W^{2,p}_{\loc}$ satisfying \eqref{eq:1}
for some $\lambda=\lambda(p)$. Under \eqref{eq:1} and
strict convexity, De Philippis and Figalli \cite{DF1} proved that
$u\in W^{2,1}_{\loc}(\Omega)$. Subsequently, De Philippis, Figalli and
Savin \cite{DFS} and, independently, Schmidt \cite{Sch} proved that
$u\in W^{2,1+\varepsilon}_{\loc}(\Omega)$ for some $\varepsilon>0$
depending only on $n$ and $\lambda$.

Recently, Maldonado \cite[Theorem~1.7]{Mal} obtained a reverse
H\"older estimate for $\|D^2u\|$ with exponent $p>1$ under a bound
$c_n/p$ on the relative mean oscillation of $f^{1/n}$ on sections.
Let $f_S$ denote the average of $f$ on a section $S\Subset\Omega$
of $u$. By \eqref{eq:1} we have
\[
 \left(\frac1{|S|}\int_S
 \biggl|\left(\frac f{f_S}\right)^{1/n}-1\biggr|^n\dd x\right)^{1/n}
 \le\lambda^{-2/n}-1.
\]
Thus his estimate gives $p_n^*(\lambda)\ge C_n/(1-\lambda)$ for
$\lambda$ sufficiently close to one.

In dimension two, De Philippis and Figalli
\cite[Section~5.2, Problem~(2)]{DF} asked whether $D^2u$ belongs
locally to weak $L^{(1+\lambda^2)/(1-\lambda^2)}$. By means of Minty
coordinates, Jin \cite[Theorem~1.1]{Jin} proved strong integrability
at this exponent. Lu, Yan, Yu and Zhou \cite{LYYZ} proved that
\[
 p_2^*(\lambda)=\frac{1+\lambda}{1-\lambda}
\]
and obtained the sharp weak estimate at this exponent.

The planar example in \cite[Theorem~1.2]{LYYZ} also gives
$p_n^*(\lambda)\le p_2^*(\lambda)$ for $n\ge3$. Indeed, let $v$ be
the function constructed there and put
\[
 u(x)=v(\xi)+\frac12|\eta|^2,\qquad
 x=(\xi,\eta)\in\R^2\times\R^{n-2}.
\]
Then $u$ is strictly convex and satisfies \eqref{eq:1}, since
$\pd u(E\times F)=\pd v(E)\times F$ for Borel sets $E\subset\R^2$
and $F\subset\R^{n-2}$, where $\pd$ denotes the subdifferential.
Moreover, $D^2u=\diag(D^2v,I_{n-2})$ a.e. and hence
$D^2u\notin L^{p_2^*(\lambda)}([0,1]^n)$.

The aim of this paper is to prove the sharp Hessian integrability in all
dimensions $n\geq2$.

\begin{theorem}\label{thm:1}
Assume $u$ is strictly convex in $\Omega$ and satisfies \eqref{eq:1} in the
Alexandrov sense. 
Let $p^*=(1+\lambda)/(1-\lambda)$.
Then, for every compact subset $K\subset\Omega$ we have
\begin{equation}\label{eq:2}
	\sup_{\tau>0}\,
	\tau^{p^*} \big|\{x\in K:\|D^2u(x)\|>\tau\}\big|
	<\infty.
\end{equation}
In particular, $u\in W^{2,p}_{\loc}(\Omega)$ for every $1\le p<p^*$.
\end{theorem}

The optimality of Theorem \ref{thm:1} can be seen from the following example.

\begin{theorem}\label{thm:2}
For every $\lambda\in(0,1)$, there exists a strictly convex function $u\in
C^1(\R^n)$ satisfying \eqref{eq:1} in $\R^n$, such that
\begin{equation}\label{eq:3}
	C_1\le
	\tau^{p^*} \big|\{x\in [0,1]^n : \|D^2u(x)\|>\tau\}\big|
	\le C_2
	\qquad (\forall\,\tau\ge \tau_0)
\end{equation}
for some positive constants $\tau_0$, $C_1$ and $C_2$. 
\end{theorem}

By Theorems~\ref{thm:1} and \ref{thm:2}, we have
\[
 p_n^*(\lambda)=\frac{1+\lambda}{1-\lambda}\qquad(n\ge2).
\]
Moreover, the weak $L^{p^*}$ estimate cannot be improved to an
$L^{p^*,b}$ estimate for any $0<b<\infty$. Indeed, for the function
in Theorem~\ref{thm:2}, by \eqref{eq:3} we have
\[
 \int_{\tau_0}^\infty
 \left(\tau^{p^*}\big|\{x\in[0,1]^n:\|D^2u(x)\|>\tau\}\big|\right)^{b/p^*}
 \frac{\dd\tau}{\tau}=\infty.
\]
In particular, for $1/3\le f\le3$ we have $D^2u\in L^{2,\infty}_{\loc}(\Omega)$,
while $D^2u$ may fail to be locally square integrable.

For general bounds $0<\lambda_0\le f\le\Lambda_0$ with
$\lambda_0<\Lambda_0$, the function $(\lambda_0\Lambda_0)^{-1/(2n)}u$
satisfies \eqref{eq:1} with $\lambda=(\lambda_0/\Lambda_0)^{1/2}$.
Thus the sharp exponent in this case is
\[
 \frac{\sqrt{\Lambda_0}+\sqrt{\lambda_0}}
      {\sqrt{\Lambda_0}-\sqrt{\lambda_0}}.
\]

The key to Theorem~\ref{thm:1} is the local truncation inequality
\eqref{eq:10} for the partial Legendre transform. In dimension two,
the first author \cite{Liu} used this transform to obtain an interior
$C^2$ estimate for H\"older continuous $f$. In this dimension the
determinant of the transverse Hessian reduces to a single second
derivative. Lu, Yan, Yu and Zhou \cite[Section~2]{LYYZ} used this
fact to derive a truncation inequality on a periodic cell.

When $n\ge3$, we control the second variation of this determinant by
the exponential penalization \eqref{eq:14} of a transverse obstacle
problem. To estimate the error due to the cutoff, we compare sections
and express the integral of the transverse cofactors in terms of the
Hessian of the Legendre transform $u^*$. Thus we improve the
integrability of $D^2u$ and $D^2u^*$ simultaneously. Starting with
$p=1$, we obtain \eqref{eq:2} after finitely many applications of
Lemma~\ref{lem:1}.

Finally, in the proof of Theorem~\ref{thm:2} we adapt the two successive
rank-one splittings in \cite[Section~5]{LYYZ} to $\R^n$. At each stage
we increase the first diagonal entry of the Hessian on a smaller set
and decrease one of the remaining entries so that the determinant on
this set is one. We use the transverse directions successively and
make all the perturbations inside the unit cube.

This paper is organized as follows. In Section~\ref{sec:2} we introduce
the smooth approximations of $u$ and the partial Legendre transform.
In Section~\ref{sec:3} we deduce Theorem~\ref{thm:1} from the local
truncation inequality stated in Proposition~\ref{prop:1}. In
Section~\ref{sec:4} we solve the transverse obstacle problem and
derive \eqref{eq:27}. In Section~\ref{sec:5} we estimate the resulting
error term and complete the proof of Proposition~\ref{prop:1}.
Section~\ref{sec:6} is devoted to the proof of Theorem~\ref{thm:2}.

\section{Preliminaries}\label{sec:2}

We shall estimate the Hessians of smooth approximations of $u$ and of
their Legendre transforms simultaneously. We first give the estimates
which are uniform for these two families. We then introduce the partial
Legendre transform in one coordinate direction.

For a convex function $v$ we denote by $\mu_v$ its Alexandrov measure,
i.e., $\mu_v(E)=|\pd v(E)|$, where $\pd v$ is the subdifferential of $v$.
We shall use the weak continuity of this measure under locally uniform
convergence of convex functions \cite[Proposition~2.4]{DF}. We use the
operator norm for matrices. By equivalence of norms the choice of norm
does not affect either \eqref{eq:2} or \eqref{eq:3}.

In dimension one, $\mu_u$ is the distributional second derivative of $u$.
Indeed, on an interval $(a,b)\Subset\Omega$ the length of the subgradient
image is $u'_-(b)-u'_+(a)$. Thus \eqref{eq:1} gives
$u\in W^{2,\infty}_{\loc}(\Omega)$ and $u''\le\lambda^{-1}$ a.e.,
which proves Theorem~\ref{thm:1} in this case. In the following we
consider $n\ge2$.

\subsection{Approximation}
Fix $x_0\in\Omega$ and let $\ell$ be a supporting affine function of $u$
at $x_0$. By strict convexity, $u-\ell$ has a positive minimum on the
boundary of a small ball centered at $x_0$ with closure in $\Omega$.
By convexity, for $h>0$ less than this minimum we have
\[
 U=\{x\in\Omega:u(x)<\ell(x)+h\}\Subset\Omega.
\]
Subtracting $\ell+h$ from $u$, we may assume that $u=0$ on $\pd U$.
It suffices to prove the assertions of Theorem~\ref{thm:1} on compact
subsets of such sections.

Write $\mu_u=f\dd x$ in $U$. Extend $f$ by 1 outside $U$ and let $f_j$
be its mollifications. Take smooth uniformly convex domains $U_j$
converging to $U$ in the Hausdorff distance. By the Dirichlet theorem
of Caffarelli, Nirenberg and Spruck \cite[Theorem~1.1]{CNS}, there
exist smooth strictly convex solutions of
\[
 \det D^2u_j=f_j\quad\text{in }U_j,\qquad u_j=0\quad\text{on }\pd U_j.
\]
Since $\lambda\le f_j\le\lambda^{-1}$ and
$\one_{U_j}f_j\to\one_U f$ in $L^1(\R^n)$, by
\cite[Theorem~2.8]{DF} we have $u_j\to u$ locally uniformly in $U$.
By Caffarelli's interior estimate \cite{Caf,DF}, $u\in C^{1,\alpha}_{\loc}(U)$
for some $\alpha\in(0,1)$ depending only on $n$ and $\lambda$.
Consequently, $\nabla u_j\to\nabla u$ locally uniformly in $U$. Indeed,
in each coordinate direction the derivative is bounded between the
backward and forward difference quotients, which for $u$ converge
uniformly on compact sets as the increment tends to zero.

Let $V=\nabla u(U)$, $V_j=\nabla u_j(U_j)$ and put
\[
 u^*(y)=\sup_{x\in U}\{x\cdot y-u(x)\}.
\]
We define $u_j^*$ similarly. By strict convexity and invariance of
domain, $\nabla u$ is a homeomorphism of $U$ onto the open set $V$.
For $y\in V$ the unique maximizer is $(\nabla u)^{-1}(y)$.
Comparing the values at the maximizers for $y$ and $y+\xi$ and letting
$\xi\to0$, we have $\nabla u^*=(\nabla u)^{-1}$ on $V$. In particular,
$u^*$ is strictly convex on each ball in $V$, since its gradient is
one-to-one.

For $y_0=\nabla u(\hat x)$, the function $u(x)-y_0\cdot x$ has a strict
minimum at $\hat x$. On the boundary of a small closed ball about
$\hat x$ in $U$ its values exceed the minimum by a positive constant.
The same separation from the value at $\hat x$ holds for $u_j(x)-y\cdot x$
when $j$ is large and $y$ is close to $y_0$. Hence the minimum is
attained inside the ball. If $y_j\to y$ in this neighborhood, any limit
point of the minimizers is $(\nabla u)^{-1}(y)$. By a finite covering,
for each compact $K^*\subset V$ and all large $j$ we have
\begin{equation}\label{eq:4}
 K^*\subset V_j,\qquad \nabla u_j^*(K^*)\subset K\Subset U,\qquad
 u_j^*\to u^*\quad\text{in }C^1(K^*),
\end{equation}
where $K$ is independent of $j$. Conversely, for each compact $K\subset U$,
$\nabla u_j(K)$ lies in a fixed compact subset of $V$ for all large $j$.
Differentiating $\nabla u_j^*(\nabla u_j(x))=x$, we get
\begin{equation}\label{eq:5}
 D^2u_j^*(\nabla u_j(x))=(D^2u_j(x))^{-1},\qquad
 \det D^2u_j^*(\nabla u_j(x))=1/f_j(x).
\end{equation}
Thus the same determinant bounds hold for $u_j^*$.

On any closed ball contained in $U$, for each $r>0$ the minimum of
\[
 u(x)-u(\tilde x)-\nabla u(\tilde x)\cdot(x-\tilde x)
\]
over pairs in the ball with $|x-\tilde x|\ge r$ is positive if there
are such pairs. By $C^1$ convergence, half this minimum is a lower
bound for the corresponding differences for $u_j$ for all large $j$.
For the finitely many remaining functions defined on the ball we use
their strict convexity. The same argument applies to $u_j^*$ on closed
balls in $V$. Thus each family has a common modulus of strict convexity
on the respective balls. Applying \cite[Theorem~2.14]{DF} on smaller
concentric balls and taking finite coverings, we obtain
\begin{equation}\label{eq:6}
 [\nabla u_j]_{C^\alpha(K)}+[\nabla u_j^*]_{C^\alpha(K^*)}\le C
 \qquad(K\Subset U,\ K^*\Subset V).
\end{equation}
Here and below the constants on fixed compact sets may depend on the
limiting function and the sets, but are independent of $j$ for all
large $j$. We need no convexity of $V$.

\subsection{The partial Legendre transform}
For the moment we denote by $u$ a member of either smooth sequence
and work in a ball compactly contained in the corresponding limiting
domain. Write $x=(t,x')$, where $t$ is any one of the $n$ coordinates.
Put
\[
 z=(s,z')=\Phi(t,x')=(u_t(t,x'),x'),\qquad
 w(s,z')=u(t,x')-st.
\]
Here $t=t(s,z')$ is the unique minimizer of $u(t,z')-st$ on the
corresponding interval.

About the image of any given point under the limiting map we may fix a
cylinder $\D=I\times B$, with $I$ a bounded interval and $B$ a ball
in $\R^{n-1}$, such that $\Phi^{-1}$ is defined on a neighborhood of
$\overline{\D}$ for all large $j$. In fact, the $t$ derivative of the
limiting function is strictly increasing on the interval. Its values at
two nearby points on either side of the given point strictly bracket
the central value. By continuity and uniform convergence of the gradients,
these inequalities persist for $s\in\overline I$, $z'\in\overline B$
if $\D$ is small enough. The inverse images of $\overline{\D}$ thus
lie in a fixed compact subset of the ball. By uniqueness, the minimizing
$t$'s converge uniformly on $\overline{\D}$.

Since $w_s=-t$ and $D_{z'}w=D_{x'}u$, we have $C^1$ convergence of the
partial transforms on $\overline{\D}$. Their limit is strictly convex in
$z'$ for each $s$. Indeed, interpolating two minimizing points with
distinct $z'$ gives a competitor on the intermediate interval, and
strict convexity of the limiting function gives the strict inequality.
By compactness, the separation from tangent planes in the $z'$ variables
at any fixed positive distance is uniform also in $s\in\overline I$.

Let $H=D^2u$. Differentiating $u_t(t(s,z'),z')=s$ gives
$t_s=1/u_{tt}$ and $D_{z'}t=-D_{x'}u_t/u_{tt}$. Hence
\begin{equation}\label{eq:7}
 \begin{split}
 a&=-w_{ss}=\frac1{u_{tt}},\qquad
 A=D^2_{z'}w=u_{x'x'}-\frac{u_{x't}u_{tx'}}{u_{tt}}>0,\\
 c&=\det A=\frac{\det H}{u_{tt}},\qquad
 \lambda a\le c\le\lambda^{-1}a.
 \end{split}
\end{equation}
By the block inverse formula, $A^{-1}=(H^{-1})_{x'x'}$, where the
subscript denotes the transverse principal block. Since $\det D\Phi=u_{tt}$
and $\cof A=cA^{-1}$, we obtain
\begin{equation}\label{eq:8}
 \dd x=a\dd z,\qquad
 \tr(\cof A)\dd z=\tr\big((\cof H)_{x'x'}\big)\dd x.
\end{equation}
In dimension two $A$ is of order one and $\cof A=(1)$.

\section{Proof of Theorem~\ref{thm:1}}\label{sec:3}

We first state an integral estimate for the partial Legendre transform.
It enables us to improve the integrability of the two Hessians by a
fixed amount until we reach the weak estimate at $p^*$.

For a positive definite matrix $H$ put
\[
 L(H)=\tr H+\tr(\cof H).
\]
Since $\cof H=(\det H)H^{-1}$, by \eqref{eq:5} we have
\begin{equation}\label{eq:9}
 f_j(x)L(D^2u_j^*(\nabla u_j(x)))=L(D^2u_j(x)).
\end{equation}
Fix $\D$ as above, $\rho\in C^\infty_c(\D)$, $0\le\rho\le1$, and a
compact subset $K$ of the ball in the $x$ variables containing
$\Phi^{-1}(\overline{\D})$ for all large $j$. We write
$r_+=\max\{r,0\}$.

\begin{proposition}\label{prop:1}
Let $u$ be a member of either smooth sequence and let $a,c$ be given
by \eqref{eq:7}. Put $\delta=2\alpha/(1-\alpha)$, where $\alpha$ is
as in \eqref{eq:6}. There exist $\sigma_0>0$ and $C>0$ such that for
all large $j$ and $0<\sigma<\sigma_0$,
\begin{equation}\label{eq:10}
 \begin{split}
 &\int_{\D}\big[(a-\sigma\rho)_+(c-\sigma\rho)_+
                   -(a-\sigma\rho)(c-\sigma\rho)\big]\dd z\\
 &\qquad\ge -C\sigma^{2+\delta}
 \int_{K\cap\{L(D^2u)>\lambda/(2\sigma)\}} L(D^2u)\dd x.
 \end{split}
\end{equation}
\end{proposition}

Assuming this for the moment, we shall prove that for every compact
$K\subset U$ and all large $j$,
\begin{equation}\label{eq:11}
 \int_{K\cap\{L(D^2u_j)>\tau\}}L(D^2u_j)\dd x
 \le C_K\tau^{1-p}\qquad(\tau\ge1)
\end{equation}
with $p=p^*$. We first prove \eqref{eq:11} for $p=1$. Taking
$0\le\eta\in C^\infty_c(U)$ equal to one on $K$, by convexity we have
\[
 \int_K\Delta u_j\dd x\le\int_{U_j}u_j\Delta\eta\dd x\le C_K.
\]
The same argument applies to $u_j^*$ on compact subsets of $V$.
Taking $K^*\Subset V$ containing $\nabla u_j(K)$, by \eqref{eq:5}
we obtain
\[
 \int_K\tr(\cof D^2u_j)\dd x
 =\int_{\nabla u_j(K)}\Delta u_j^*\dd y\le C_{K^*}.
\]
This proves the required integral bound.

Moreover, if \eqref{eq:11} holds for some $p\ge1$, it also holds for
$u_j^*$ on every compact subset $K^*$ of $V$. In fact, by
\eqref{eq:4} and \eqref{eq:9},
\[
 \int_{K^*\cap\{L(D^2u_j^*)>\tau\}}L(D^2u_j^*)\dd y
 \le\int_{K\cap\{L(D^2u_j)>\lambda\tau\}}L(D^2u_j)\dd x,
\]
where $K\Subset U$ contains $\nabla u_j^*(K^*)$. For $\lambda\tau<1$
we use the integral bound just proved.

\begin{lemma}\label{lem:1}
If \eqref{eq:11} holds for $1\le p<p^*$, then it holds with $p$
replaced by $q=\min\{p^*,p+\delta/2\}$.
\end{lemma}

\begin{proof}
Take $\rho=1$ on a smaller cylinder $\D'\Subset\D$ about the image of
the given point under the limiting map. As in Proposition~\ref{prop:1},
we suppress the index $j$. By \eqref{eq:11}, the right hand side of
\eqref{eq:10} is bounded below by $-C\sigma^{p+1+\delta}$ for $\sigma$
small. Following \cite[Proposition~2.2]{LYYZ}, put
\[
 v_0=\min\{a,c\},\qquad I(\sigma)=\int_{\D}(\sigma\rho-v_0)_+^2\dd z.
\]
For $r\ge0$, by \eqref{eq:7} we have
\[
 \begin{split}
 (a-r)_+(c-r)_+-(a-r)(c-r)
 &=(r-v_0)_+(\max\{a,c\}-r)\\
 &\le\lambda^{-1}(r-v_0)_+(v_0-\lambda r).
 \end{split}
\]
Taking $r=\sigma\rho$ and using \eqref{eq:10}, we obtain
\begin{equation}\label{eq:12}
 \begin{split}
 -C\sigma^{p+1+\delta}
 &\le\int_{\D}(\sigma\rho-v_0)_+(v_0-\lambda\sigma\rho)\dd z\\
 &=(1-\lambda)\sigma\int_{\D}\rho(\sigma\rho-v_0)_+\dd z-I(\sigma)\\
 &=\frac{1-\lambda}{2}\sigma I'(\sigma)-I(\sigma).
 \end{split}
\end{equation}
Here the derivative of the integrand in $I$ is bounded by $2\sigma$.
Since $q+1\le p^*+1=2/(1-\lambda)$, by \eqref{eq:12},
\[
 \frac{\dd}{\dd\sigma}\big(\sigma^{-q-1}I(\sigma)\big)
 =\sigma^{-q-2}\big(\sigma I'(\sigma)-(q+1)I(\sigma)\big)
 \ge -C\sigma^{p+\delta-q-1}.
\]
We have $p+\delta-q\ge\delta/2>0$, also when $q=p^*$. Integrating
from $\sigma$ to a fixed small $\sigma_1$ and using
$I(\sigma_1)\le\sigma_1^2|\D|$ gives
\begin{equation}\label{eq:13}
 I(\sigma)\le C\sigma^{q+1}\qquad(0<\sigma<\sigma_1).
\end{equation}

Since $v_0\le a$, we have $I(2\sigma)\ge\sigma^2|\D'\cap\{a<\sigma\}|$.
Combining \eqref{eq:7}, \eqref{eq:8} and \eqref{eq:13}, we get
\[
 \begin{split}
 |\{x\in\Phi^{-1}(\D'):u_{tt}(x)>\sigma^{-1}\}|
 &=\int_{\D'\cap\{a<\sigma\}}a\dd z\\
 &\le\sigma^{-1}I(2\sigma)\le C\sigma^q
 \end{split}
\]
for $0<2\sigma<\sigma_1$. By uniform convergence of the gradients,
$\Phi^{-1}(\D')$ contains a fixed neighborhood of the given point for
all large $j$. Taking a finite covering for each coordinate direction
and using $\{\Delta u_j>\tau\}\subset\bigcup_i\{(u_j)_{ii}>\tau/n\}$,
we have
\[
 |\{x\in K:\Delta u_j>\tau\}|\le C_K\tau^{-q}\qquad(\tau>0),
\]
where for bounded $\tau$ we have enlarged $C_K$.

Applying the same argument to $u_j^*$ with the same starting exponent
$p$, by \eqref{eq:5} we obtain
\[
 \begin{split}
 |\{x\in K:\tr(\cof D^2u_j)>\tau\}|
 &\le\lambda^{-1}|\{y\in K^*:\Delta u_j^*>\lambda\tau\}|\\
 &\le C_K\tau^{-q},
 \end{split}
\]
where $K^*\Subset V$ contains $\nabla u_j(K)$. Thus the distribution
function of $L(D^2u_j)$ on $K$ is bounded by $C_K\tau^{-q}$. Since
$q>1$, integration gives
\[
 \int_{K\cap\{L(D^2u_j)>\tau\}}L(D^2u_j)\dd x
 \le C_K\left(\tau^{1-q}+\int_\tau^\infty r^{-q}\dd r\right)
 =C_K\frac q{q-1}\tau^{1-q}.\qedhere
\]
\end{proof}

\begin{proof}[Proof of Theorem~\ref{thm:1}]
Starting with $p=1$, after finitely many applications of
Lemma~\ref{lem:1} we obtain \eqref{eq:11} with $p=p^*$. At each
application the preceding estimate is available on every fixed compact
subset of $U$, and the gain $\delta/2$ before the last application is
independent of the compact set.

Take $K\subset U'\Subset U$, where $U'$ is open. By \eqref{eq:11}
on $\overline{U'}$, we have
\[
 |\{x\in U':\Delta u_j(x)>\tau\}|\le C_{U'}\tau^{-p^*}
 \qquad(\tau>0).
\]
Since $u_j\to u$ locally uniformly, the positive measures
$\Delta u_j\dd x$ converge weakly on compact subsets to the distributional
Laplacian of $u$. Thus for any open set $O\subset U'$,
\[
 \begin{split}
 \Delta u(O)&\le\liminf_{j\to\infty}\int_O\Delta u_j\dd x\\
 &\le\int_0^\infty\min\{|O|,C_{U'}\tau^{-p^*}\}\dd\tau
 \le C|O|^{1-1/p^*}.
 \end{split}
\]
By outer regularity the same estimate holds on every Borel subset of
$K$. Hence $\Delta u$ is absolutely continuous. Since the Hessian
measure is positive semidefinite, by testing in the directions
$e_i\pm e_k$ we have
\[
 |D_{ik}u|\le\tfrac12(D_{ii}u+D_{kk}u)\le\Delta u
\]
as measures. Consequently $D^2u$ is absolutely continuous as well.

We use the same notation for $D^2u$, $\Delta u$ and their densities. For
$E_\tau=K\cap\{\Delta u>\tau\}$ we have
\[
 \tau|E_\tau|\le\int_{E_\tau}\Delta u\dd x\le C|E_\tau|^{1-1/p^*}.
\]
Since $\|D^2u\|\le\Delta u$ a.e., this proves \eqref{eq:2} on $K$.
A finite covering by compact subsets of sections gives \eqref{eq:2}
on any compact subset of $\Omega$. For $1\le p<p^*$, integration of
the distribution function against $p\tau^{p-1}\dd\tau$ gives
$D^2u\in L^p_{\loc}(\Omega)$. Since $u$ is locally Lipschitz, this
proves the last assertion.
\end{proof}

\section{A transverse obstacle problem}\label{sec:4}

It remains to prove Proposition~\ref{prop:1}. On each slice we shall
replace $w$ by the largest convex function below $w$ whose Alexandrov
measure is at least $\sigma\rho\dd z'$. We first estimate the change
in the integral of the transverse determinant against $a$. We then
estimate the change in its integral against $\rho$.

Fix a smooth approximation as in Proposition~\ref{prop:1} and its
partial transform $w$ on a neighborhood of $\overline{\D}$. In this
section we write $D=D_{z'}$, $m=n-1$ and $B=B_R(z'_B)$. For a function
$v$ convex in $z'$ we denote its Alexandrov measure on a slice by
$\mu_v^{z'}$. In integrals over $\D$ we use the same notation for the
measure obtained by integrating the slice measures in $s$. Integrals
without a domain of integration are over $\D$.

\subsection{The penalized equation}
For $0\le\gamma\le\sigma<1$ and $\varepsilon>0$, put
$\beta(r)=\exp(r/\varepsilon)$. We consider
\begin{equation}\label{eq:14}
 \det D^2\psi=\gamma\rho+\beta(\psi-w)\quad\text{in }B,\qquad
 \psi=w\quad\text{on }\pd B.
\end{equation}
We justify first the differentiations of $\psi$ with respect to
$\gamma$ and $s$.

\begin{lemma}\label{lem:2}
For $s\in\overline I$ there is a unique convex solution of
\eqref{eq:14} in $C^{2,\xi}(\overline B)$, $0<\xi<1/2$. It depends
smoothly on $(\gamma,s)$ with values in this space. Moreover,
\begin{equation}\label{eq:15}
 \begin{split}
 w+C_1(|z'-z'_B|^2-R^2)&\le\psi\le w+C_2\varepsilon,\\
 0<\det D^2\psi&\le \sigma+\max\{1,\sup_{\D}c\},
 \end{split}
\end{equation}
and $\psi\ge w-C_2\varepsilon$ if $\gamma=0$. Here $C_1,C_2$ may
depend on $B$ and $w$, but are independent of $\gamma,s,\varepsilon$.
\end{lemma}

\begin{proof}
For $0\le\theta\le1$ we solve the Dirichlet problem with the same
boundary values and right hand side $g_\theta(z',\psi)$, where
\[
 g_\theta(z',r)=(1-\theta)c(s,z')
       +\theta\big(\gamma\rho(s,z')+\beta(r-w(s,z'))\big).
\]
For $\theta=0$ we have the solution $w$. Since $g_\theta$ is
nondecreasing in $r$, comparison gives uniqueness. At any solution
with positive definite Hessian the linearization of the logarithmic
equation is
\[
 \varphi\longmapsto
 \tr\big((D^2\psi)^{-1}D^2\varphi\big)
 -\pd_r\log g_\theta(z',\psi)\varphi.
\]
By the linear Dirichlet theorem \cite[Chapter~6]{GT}, this is an
isomorphism of the subspace of $C^{2,\xi}(\overline B)$ with zero
boundary values onto $C^\xi(\overline B)$. Openness follows from the
implicit function theorem.

Choose $C_1$ so large that the determinant of the Hessian of the
lower barrier in \eqref{eq:15} exceeds $\max\{\sup_{\D}c,2\}$.
At this barrier $g_\theta$ is at most this maximum. Choose $C_2>0$
such that $e^{-C_2}<\inf_{\D}c\le\sup_{\D}c<e^{C_2}$.
Then $w+C_2\varepsilon$ is an upper barrier for all $\theta$, and
$w-C_2\varepsilon$ is a lower barrier if $\gamma=0$. This proves
the bounds for $\psi$ by comparison.

The lower barrier gives an upper bound for the outer normal derivative
of $\psi$ on $\pd B$. The chord joining antipodal points gives a lower
bound by convexity. Since the tangential derivatives are prescribed,
monotonicity of directional derivatives along lines gives
$\|D\psi\|_\infty\le C$. Consequently, for $F_\theta(z')=g_\theta(z',\psi(z'))$
we have, uniformly in $\theta$,
\[
 F_\theta\ge\min\{\inf_{\D}c,e^{-C_1R^2/\varepsilon}\}>0,\qquad
 \|F_\theta\|_{C^{0,1}(\overline B)}\le C_\varepsilon.
\]
For $m\ge2$, applying the global estimate of Trudinger and Wang
\cite[Theorem~1.1]{TW} with exponent $1/2$ on the ball and with
boundary data $w$, we obtain
$\|\psi\|_{C^{2,1/2}(\overline B)}\le C_\varepsilon$.
For $m=1$ this follows immediately from $\psi''=F_\theta$.
The lower bound for $F_\theta$ now bounds the eigenvalues of $D^2\psi$
away from zero. Compactness in $C^{2,\xi}(\overline B)$ proves
closedness. This gives a solution at $\theta=1$.

Applying the same isomorphism to the equation for $\psi-w$ with zero
boundary values proves smooth dependence on $\gamma,s$. At the endpoints
we use positivity of the right hand side at the solution to apply the
implicit function theorem in a neighborhood of the parameter. Finally,
at a positive maximum of $\psi-w$ we have
$\beta(\psi-w)\le\det D^2\psi\le c$. If the maximum is zero,
$\beta(\psi-w)\le1$. This gives the determinant bound in \eqref{eq:15}.
\end{proof}

\subsection{An integral estimate}
We shall use the exponential in \eqref{eq:14} to estimate the second
variation of the determinant. The resulting estimate will be independent
of the ellipticity constants in Lemma~\ref{lem:2}.

\begin{lemma}\label{lem:3}
For $0<\sigma<1$ there is a Borel function $v\le w$, continuous and
convex in $z'$ on each closed slice and equal to $w$ on $I\times\pd B$,
such that, writing $G=\{v<w\}$ and $h=w-v$, we have
\begin{align}
 \mu_v^{z'}&\ge\sigma\rho\dd z,\qquad
 \mu_v^{z'}\big|_G=\sigma\rho\dd z\big|_G,\label{eq:16}\\
 \int a\dd\mu_v^{z'}-\int ac\dd z&\ge-C_\rho\sigma\int h\dd z.
 \label{eq:17}
\end{align}
Moreover, for all sufficiently small $\sigma>0$ we have $v=w$ in a
fixed neighborhood of $\pd B$ in $B$ for every $s\in I$. The constant
$C_\rho$, this neighborhood and the upper bound on $\sigma$ are
independent of $j$.
\end{lemma}

\begin{proof}
Let $\psi$ solve \eqref{eq:14}. Put
\[
 d=\psi-w,\qquad Q=\cof D^2\psi,\qquad
 \mathcal L\varphi=Q:D^2\varphi-\beta'(d)\varphi,
\]
where $P:M=\tr(P^TM)$. Denote differentiation in $\gamma$ by a dot.
By Lemma~\ref{lem:2} we may differentiate \eqref{eq:14} to obtain
\begin{equation}\label{eq:18}
 \mathcal L\dot\psi=\rho\quad\text{in }B,\qquad
 \dot\psi=0\quad\text{on }\pd B.
\end{equation}
In particular, $\dot\psi\le0$ by the maximum principle.

We shall estimate $J(\gamma)=\int a\det D^2\psi\dd z$. Since the
columns of $Q$ are divergence free, integrating twice by parts in $z'$
gives
\begin{equation}\label{eq:19}
 \begin{split}
 J'(\gamma)&=\int a\, Q:D^2\dot\psi\dd z\\
 &=\int \dot\psi\, Q:D^2a\dd z+
 \int_I\int_{\pd B}a(\nu^TQ\nu)\pd_\nu\dot\psi\dd S\dd s\\
 &\ge\int \dot\psi\, Q:D^2a\dd z.
 \end{split}
\end{equation}
Here $\nu$ is the outer unit normal and $\pd_\nu\dot\psi\ge0$ by
\eqref{eq:18}. The divergence identity follows for a smooth Hessian by
expanding the minors and commuting derivatives. The integrations by
parts with $Q$ follow by approximating $\psi$ in $C^2(\overline B)$,
since only $Q$ itself occurs in the resulting formulas.

Let $P=D^2\psi$ and $M=D^2\psi_s$. Denote the second derivative of
$\det(P+rM)$ at $r=0$ by $\det{}''(P)[M,M]$. Differentiating
\eqref{eq:14} twice in $s$ and noting that $\psi_{ss}=d_{ss}-a$, we get
\begin{equation}\label{eq:20}
 Q:D^2a=\mathcal L d_{ss}-\gamma\rho_{ss}
       +\det{}''(P)[M,M]-\beta''(d)d_s^2.
\end{equation}
For $N=P^{-1/2}MP^{-1/2}$, expanding $\det(I+rN)$ gives
\[
 \begin{split}
 \det{}''(P)[M,M]
 &=\det P\big((\tr N)^2-\tr(N^2)\big)\\
 &\le\frac{(Q:M)^2}{\det P}
 =\frac{(\gamma\rho_s+\beta'(d)d_s)^2}{\gamma\rho+\beta(d)}\\
 &\le\gamma\frac{\rho_s^2}{\rho}+\beta''(d)d_s^2.
 \end{split}
\]
In the last line we used Cauchy's inequality and
$(\beta')^2=\beta\beta''$. We set $\rho_s^2/\rho=0$ where $\rho=0$.
Extending $\rho$ by zero and using its nonnegativity in Taylor's
inequality in $s$, we have $\rho_s^2\le2\|\rho_{ss}\|_\infty\rho$.

Since $\dot\psi\le0$, this upper bound for the second variation gives
a lower bound in \eqref{eq:19}. Moreover, both $d_{ss}$ and $\dot\psi$
vanish on $\pd B$. By \eqref{eq:18} and the compact support of $\rho$,
\[
 \int\dot\psi\,\mathcal L d_{ss}\dd z
 =\int d_{ss}\mathcal L\dot\psi\dd z
 =\int\rho d_{ss}\dd z=\int\rho_{ss}d\dd z.
\]
Combining these estimates with \eqref{eq:19} and \eqref{eq:20} yields
\[
 J'(\gamma)\ge
 \int\left((d-\gamma\dot\psi)\rho_{ss}
           +\gamma\dot\psi\,\frac{\rho_s^2}{\rho}\right)\dd z.
\]
By monotonicity in $\gamma$ we have
\[
 \int_0^\sigma|d(\gamma)|\dd\gamma
 \le\sigma(|d(0)|+|d(\sigma)|),\qquad
 \int_0^\sigma\gamma|\dot\psi|\dd\gamma
 \le\sigma(d(0)-d(\sigma)).
\]
It follows that
\begin{equation}\label{eq:21}
 J(\sigma)-J(0)\ge -C_\rho\sigma
       \int\big(|d(0)|+|d(\sigma)|\big)\dd z.
\end{equation}

We next let $\varepsilon\downarrow0$ with $w$ fixed. At $\gamma=0$,
by Lemma~\ref{lem:2} we have uniform convergence to $w$. At
$\gamma=\sigma$, fix $s\in I$. By convexity and \eqref{eq:15} we may
take a subsequence converging locally uniformly in $B$ to a convex
function $v\le w$. The barriers in \eqref{eq:15} give uniform
convergence up to $\pd B$ and $v=w$ there. By weak continuity,
$\mu_v^{z'}\ge\sigma\rho\dd z'$ on the slice. On compact subsets of
$G_s=\{z'\in B:v(s,z')<w(s,z')\}$ the exponential tends uniformly
to zero. Hence $\mu_v^{z'}=\sigma\rho\dd z'$ on $G_s$.

We claim that $v$ is the largest continuous convex minorant $b$ of $w$
on $\overline B$ with $\mu_b^{z'}\ge\sigma\rho\dd z'$. For $\eta>0$ put
\[
 b_\eta=b+\eta(|z'-z'_B|^2-2R^2).
\]
By mollification and the inequality
$\det(P+2\eta I)\ge\det P+(2\eta)^m$ for $P\ge0$, we have
$\mu_{b_\eta}^{z'}\ge\mu_b^{z'}+(2\eta)^m\dd z'$. If
$O=\{v<b_\eta\}$ is nonempty, then $O\Subset B$ and $O\subset G_s$.
For any supporting plane of $b_\eta$ at a point of $O$, the difference
of $v$ and the plane is negative there and nonnegative on $\pd O$.
It attains its minimum on $\overline O$ at an interior point. By
convexity the slope belongs to $\pd v(O)$. Consequently,
\[
 \int_O\sigma\rho\dd z'+(2\eta)^m|O|
 \le\mu_{b_\eta}^{z'}(O)\le\mu_v^{z'}(O)=\int_O\sigma\rho\dd z',
\]
a contradiction. Letting $\eta\downarrow0$ proves the claim.

By uniqueness the whole family converges on each slice. In particular
$v$ is Borel measurable. At any point of $B\setminus G_s$ every
supporting plane of $v$ also supports $w$. Since $w$ is differentiable,
the two subdifferentials agree there. Taking subgradient images of
Borel subsets of the contact set gives, on the whole slice,
\begin{equation}\label{eq:22}
 \dd\mu_v^{z'}=
 \big(\sigma\rho\one_{G_s}+c\one_{B\setminus G_s}\big)\dd z'.
\end{equation}
This formula justifies integration of the measures in $s$ and proves
\eqref{eq:16}. By the determinant bound in \eqref{eq:15} the contribution
of a boundary strip to $J$ tends to zero with its width, uniformly in
$\varepsilon$ for fixed $w$. Thus weak convergence on each slice and
dominated convergence in $s$ give
\[
 \lim_{\varepsilon\downarrow0}J(0)=\int ac\dd z,\qquad
 \lim_{\varepsilon\downarrow0}J(\sigma)=\int a\dd\mu_v^{z'}.
\]
Since $d(0)\to0$ and $d(\sigma)\to-h$, by \eqref{eq:15} and
\eqref{eq:21} we obtain \eqref{eq:17}.

Finally, choose $r>0$ so that every $z'_0$ in a fixed neighborhood of
$\pd B$ has distance at least $2r$ from the projection of $\supp\rho$
onto $B$. Let $\ell$ be the tangent plane of $w(s,\cdot)$ at $z'_0$.
By the uniform separation of the partial transforms from their tangent
planes at distance at least $r$, for a fixed $\eta>0$ independent of
$s,z'_0$ and $j$ we have
\[
 b(z')=\ell(z')+\eta(|z'-z'_0|-r)_+^3\le w(s,z').
\]
At distance $d_0\ge2r$ the radial eigenvalue of $D^2b$ is
$6\eta(d_0-r)$ and the tangential eigenvalues, if any, are
$3\eta(d_0-r)^2/d_0$. These have a uniform positive lower bound.
Thus $b$ is convex and $\mu_b^{z'}\ge\sigma\rho\dd z'$ for all
sufficiently small $\sigma$. By the claim $b\le v$, and equality with
$w$ follows at $z'_0$.
\end{proof}

\subsection{The cutoff in the transverse variables}
We now use the equality near $\pd B$ to compare masses on $G_s$.
Applying the same comparison after addition of a quadratic function
will give the required estimate for the cofactors.

\begin{lemma}\label{lem:4}
For $\sigma>0$ sufficiently small we have
\begin{align}
 \int_G c\dd z&=\sigma\int_G\rho\dd z,\label{eq:23}\\
 \left|\int\rho\dd\mu_v^{z'}-\int\rho c\dd z\right|
 &\le\|D^2\rho\|_\infty\|h\|_\infty\int_G\tr(\cof A)\dd z.
 \label{eq:24}
\end{align}
Here $\|h\|_\infty=\sup_{\D}h$.
\end{lemma}

\begin{proof}
Fix $s\in I$ and let $G_s$ be as in the proof of Lemma~\ref{lem:3}.
For $0\le b\le1$ put $v_b=(1-b)w+bv$ and $q(z')=|z'|^2/2$.
We claim that
\begin{equation}\label{eq:25}
 \mu_{v_b+rq}^{z'}(G_s)=\mu_{w+rq}^{z'}(G_s)\qquad(r\ge0).
\end{equation}
As in \eqref{eq:22}, the subdifferentials of $v_b+rq$ and $w+rq$
agree at every point of $B\setminus G_s$. Thus their measures agree
on every Borel subset of $B\setminus G_s$.

Take a concentric ball $B'\Subset B$ containing $\overline{G_s}$ and
the projection of $\supp\rho$, with $v=w$ in a neighborhood of $\pd B'$.
For smooth convex functions $F_0,F_1$ agreeing near $\pd B'$, let
$F_\theta=(1-\theta)F_0+\theta F_1$. By the divergence identity,
\[
 \begin{split}
 &\int_{B'}(\det D^2F_1-\det D^2F_0)\dd z'\\
 &=\int_0^1\int_{B'}(\cof D^2F_\theta):D^2(F_1-F_0)\dd z'\dd\theta\\
 &=\int_0^1\int_{\pd B'}\nu^T(\cof D^2F_\theta)D(F_1-F_0)
                  \dd S\dd\theta=0.
 \end{split}
\]
Let a subscript $\ell$ denote mollification in $z'$ at scale $1/\ell$.
Applying this identity to $w_\ell+rq$ and $(v_b)_\ell+rq$ gives
\begin{equation}\label{eq:26}
 \int_{B'}\det(D^2(v_b)_\ell+rI)\dd z'
 =\int_{B'}\det(D^2w_\ell+rI)\dd z'
\end{equation}
for all large $\ell$. Passing to the limit gives equality of the two
masses on $B'$, since both limiting measures give zero mass to $\pd B'$
by smoothness near $\pd B'$. This proves \eqref{eq:25}. Taking $b=1$,
$r=0$ and using \eqref{eq:16} gives \eqref{eq:23} upon integration in $s$.

We next compare the coefficients of $r$ in \eqref{eq:25}. For fixed $b$
the coefficients of the polynomial of measures
\[
 \det(D^2(v_b)_\ell+rI)\dd z'
\]
converge weakly on compact subsets of $B$. Indeed, they are linear
combinations of its values at $m+1$ distinct nonnegative numbers $r$,
and at each such number we have weak convergence. Thus
$\mu_{v_b+rq}^{z'}$ is the resulting polynomial of measures for every
$r\ge0$. Denote its coefficient of $r$ by $\nu_b$. We have
\[
 \tr(\cof D^2(v_b)_\ell)\dd z'\ \rightharpoonup\ \nu_b,\qquad
 \nu_b\ge0,\qquad
 \nu_b(G_s)=\int_{G_s}\tr(\cof A)\dd z'.
\]
The last equality follows from \eqref{eq:25} by evaluating the
polynomials on $G_s$. In particular, we have made no assumption on
$\pd G_s$. Moreover, comparing the coefficients of $r$ in \eqref{eq:26}
bounds the masses of the mollified trace measures on $B'$ independently
of $b$ and $\ell$.

Since $(v_b)_\ell=w_\ell-bh_\ell$, integrating twice by parts gives
\[
 \begin{split}
 &\int_{B'}\rho(\det D^2v_\ell-\det D^2w_\ell)\dd z'\\
 &\qquad=-\int_0^1\int_{B'}h_\ell(\cof D^2(v_b)_\ell):D^2\rho\dd z'\dd b.
 \end{split}
\]
The absolute value of the last integral is at most
\[
 \|D^2\rho\|_\infty
 \int_0^1\int_{B'}h_\ell\tr(\cof D^2(v_b)_\ell)\dd z'\dd b.
\]
For all large $\ell$ the functions $h_\ell$ are supported in a fixed
compact subset of $B'$ and converge uniformly to $h$. By the mass bound
and dominated convergence in $b$, the last expression converges to
\[
 \|D^2\rho\|_\infty\int_0^1\int_{B'}h\dd\nu_b\dd b
 \le\|D^2\rho\|_\infty\|h\|_\infty\int_{G_s}\tr(\cof A)\dd z',
\]
where we used $h=0$ off $G_s$. Integrating in $s$ proves \eqref{eq:24}.
\end{proof}

We combine Lemmas~\ref{lem:3} and \ref{lem:4}. By \eqref{eq:16} and
\eqref{eq:22},
\[
 0\le\mu_v^{z'}-\sigma\rho\dd z\le(c-\sigma\rho)_+\dd z.
\]
Multiplying by $(a-\sigma\rho)_+$ and then using
$(a-\sigma\rho)_+\ge a-\sigma\rho$, by \eqref{eq:17} and \eqref{eq:24}
we obtain
\begin{equation}\label{eq:27}
 \begin{split}
 &\int\big[(a-\sigma\rho)_+(c-\sigma\rho)_+
                -(a-\sigma\rho)(c-\sigma\rho)\big]\dd z\\
 &\qquad\ge\int(a-\sigma\rho)(\dd\mu_v^{z'}-c\dd z)\\
 &\qquad\ge -C_\rho\sigma\|h\|_\infty
            \left(|G|+\int_G\tr(\cof A)\dd z\right).
 \end{split}
\end{equation}

\section{Proof of Proposition~\ref{prop:1}}\label{sec:5}

By \eqref{eq:27} we need to estimate the height of $w-v$ and the
integral over $G$. For the former we compare a section of $v$ with
the projection of a section of $u$. For the latter we use the equality
of masses in \eqref{eq:23}.

\begin{lemma}\label{lem:5}
For $\delta$ as in Proposition~\ref{prop:1}, we have
\begin{equation}\label{eq:28}
 \|w-v\|_\infty\le C\sigma^{1+\delta}
\end{equation}
for all sufficiently small $\sigma>0$, uniformly in $j$.
\end{lemma}

\begin{proof}
Fix $s\in I$. We may assume that $b=\max_{\overline B}(w-v)>0$ on
this slice. Let $z'_0$ be a point of maximum and $\ell$ the tangent
plane of $w(s,\cdot)$ at $z'_0$. Then $\ell-b\le w-b\le v$ with equality
at $z'_0$. The section
\[
 S=\{z'\in B:v(s,z')<\ell(z')-b/2\}
\]
is compactly contained in $G_s$, since $v=w\ge\ell$ on the contact set
and near $\pd B$. The function $v-\ell+b/2$ vanishes on $\pd S$ and
has minimum $-b/2$.

By the Alexandrov maximum principle and \eqref{eq:16},
\begin{equation}\label{eq:29}
 b^{n-1}\le C_n|S|\mu_v^{z'}(S)\le C_n\sigma|S|^2.
\end{equation}
Indeed, by John's lemma take an affine map $T$ with linear part $P$
such that $B_1\subset T(S)\subset B_{n-1}$. The subgradient image of
$(v-\ell+b/2)\circ T^{-1}$ on $T(S)$ has volume
$|\det P|^{-1}\mu_v^{z'}(S)$, where $|\det P|^{-1}\le C_n|S|$.
Applying the maximum principle on $T(S)$ gives the first inequality
in \eqref{eq:29} (see \cite[Theorem~2.6 and Lemma~2.15]{DF}).
In particular $b\le C\sigma^{1/(n-1)}$ since $S\subset B$.

For $x'\in S$ we have $w(s,x')\le v(s,x')+b<\ell(x')+b/2$.
The affine function $st+\ell(x')$ supports $u$ at
$(t(s,z'_0),z'_0)$, by the identities for the first derivatives of
$w$. In the ball in the $x$ variables consider the section
\[
 U_b=\{(t,x'):u(t,x')<st+\ell(x')+b\}.
\]
The point of contact lies in a fixed compact subset of the ball.
By the preliminary bound on $b$ and uniform separation from supporting
planes, $U_b$ is compactly contained in the ball for all sufficiently
small $\sigma$.

We claim that $|U_b|\le Cb^{n/2}$. Let an inscribed John ellipsoid of
$U_b$ have semiaxes $r_1,\ldots,r_n$. In coordinates $\xi$ along its
principal axes about its center, the quadratic function
\[
 \frac{\lambda^{1/n}}2\left(\prod_{i=1}^n r_i\right)^{2/n}
 \left(\sum_{i=1}^n\frac{\xi_i^2}{r_i^2}-1\right)
\]
vanishes on its boundary and has Hessian determinant $\lambda$.
By comparison, $u-st-\ell-b$ lies below this function on the ellipsoid.
Since $u-st-\ell-b\ge-b$, evaluating at its center gives
\[
 \frac{\lambda^{1/n}}2\left(\prod_{i=1}^n r_i\right)^{2/n}\le b,\qquad
 |U_b|\le n^n\kappa_n\prod_{i=1}^n r_i\le Cb^{n/2},
\]
where $\kappa_n$ is the volume of the unit ball in $\R^n$.

For each $x'\in S$, at $t=t(s,x')$ we have $u_t(t,x')=s$ and
$u(t,x')-st-\ell(x')<b/2$. By \eqref{eq:6}, for $|r|$ small,
\[
 u(t+r,x')-s(t+r)-\ell(x')\le b/2+C|r|^{1+\alpha}.
\]
Since $\Phi^{-1}(\overline{\D})$ stays a fixed positive distance from
the boundary of the ball, the fiber of $U_b$ over each $x'\in S$
contains an interval of length at least $C_0 b^{1/(1+\alpha)}$.
Combining this with \eqref{eq:29}, we obtain
\[
 C_1 b^{(n-1)/2}\sigma^{-1/2}\le |S|
 \le Cb^{-1/(1+\alpha)}|U_b|\le Cb^{n/2-1/(1+\alpha)}.
\]
Thus $b^{(1-\alpha)/(1+\alpha)}\le C\sigma$. Since the constants are
independent of $s$ and $(1+\alpha)/(1-\alpha)=1+\delta$, this proves
\eqref{eq:28}.
\end{proof}

\begin{proof}[Proof of Proposition~\ref{prop:1}]
Put $E=\Phi^{-1}(G)\subset K$. By \eqref{eq:7}, \eqref{eq:8} and
\eqref{eq:23} we have
\begin{equation}\label{eq:30}
 |E|=\int_G a\dd z\le\lambda^{-1}\int_G c\dd z
 =\lambda^{-1}\sigma\int_G\rho\dd z\le\lambda^{-1}\sigma|G|.
\end{equation}
Moreover, by \eqref{eq:8},
\begin{equation}\label{eq:31}
 \begin{split}
 |G|+\int_G\tr(\cof A)\dd z
 &=\int_E\big(u_{tt}+\tr((\cof D^2u)_{x'x'})\big)\dd x\\
 &\le\int_E L(D^2u)\dd x.
 \end{split}
\end{equation}
We use \eqref{eq:30} to remove the part of the last integral where
$L(D^2u)$ is small. In fact, by \eqref{eq:30} and \eqref{eq:31},
\[
 \begin{split}
 \int_E L(D^2u)\dd x
 &\le\frac{\lambda}{2\sigma}|E|
       +\int_{K\cap\{L(D^2u)>\lambda/(2\sigma)\}}L(D^2u)\dd x\\
 &\le\frac12\int_E L(D^2u)\dd x
       +\int_{K\cap\{L(D^2u)>\lambda/(2\sigma)\}}L(D^2u)\dd x.
 \end{split}
\]
Moving the first integral on the right to the left and using
\eqref{eq:31} in \eqref{eq:27}, we obtain \eqref{eq:10} by
Lemma~\ref{lem:5}.
\end{proof}

\section{Sharpness}\label{sec:6}

We prove Theorem~\ref{thm:2} for $n\ge2$ by successive rank-one
splittings, following \cite[Section~5]{LYYZ}. For the method we also
refer to \cite{AFS,Far}. We increase the first diagonal entry and
choose successively one of the remaining entries to restore the
determinant to one.

\subsection{Two splittings}
Let
\[
 A=\diag(t,b_2,\ldots,b_n),\qquad
 t\ge1,\quad 0<b_i\le1,\quad\det A=1.
\]
Fix $i\in\{2,\ldots,n\}$, $\lambda<\lambda'<1$ and
$1<s<\min\{2,(\lambda')^{-1}\}$. We define four diagonal matrices
by giving the two entries which change. All other entries agree with
those of $A$.
\[
 \begin{array}{c|cc|c}
       &11&ii&\det\\ \hline
 M_-   &\lambda't&b_i&\lambda'\\
 B     &st&b_i&s\\
 M_+   &st&b_i/(\lambda's)&1/\lambda'\\
 A'    &st&b_i/s&1
 \end{array}
\]
Putting
\[
 \ell=\frac{s-1}{s-\lambda'},\qquad
 \theta=\frac{1-\lambda's}{s-\lambda'},
\]
we have $\lambda'\ell+\theta=1-\ell$ and
\begin{equation}\label{eq:32}
 A=\ell M_-+(1-\ell)B,\qquad
 B=\frac{\lambda'\ell}{1-\ell}M_++\frac{\theta}{1-\ell}A'.
\end{equation}
All weights are positive. The first segment varies only in entry $11$
and the second only in entry $ii$. Hence the determinant is affine
on each segment. For every matrix $M$ on either segment,
\begin{equation}\label{eq:33}
 M>0,\qquad \lambda'\le\det M\le(\lambda')^{-1},\qquad
 M_{11}\ge\lambda't,\qquad \|M\|\le C_\lambda t,
\end{equation}
where $C_\lambda=\max\{2,\lambda^{-1}\}$.

We next realize \eqref{eq:32} by smooth perturbations.

\begin{lemma}\label{lem:6}
Let $E$ be a nonempty finite union of open cubes with pairwise disjoint
closures. Assume that $u$ is smooth near $\overline E$ and $D^2u=A$
on $E$. For any $0<\varepsilon<1$ and $\eta>0$ there exist
$\varphi\in C^\infty_c(E)$ with $\|\varphi\|_{C^1}<\eta$ and a finite
union $E'\Subset E$ of open cubes with pairwise disjoint closures such
that, for $\tilde u=u+\varphi$,
\begin{align}
 D^2\tilde u&=A'\quad\text{on }E',\qquad
 \left|\frac{|E'|}{\theta|E|}-1\right|\le\varepsilon,\label{eq:34}\\
 D^2\tilde u&>0,\qquad
 \lambda<\det D^2\tilde u<\lambda^{-1}\quad\text{on }E,\label{eq:35}\\
 \frac{\lambda t}2&\le\tilde u_{11}\le\|D^2\tilde u\|\le2C_\lambda t
 \quad\text{on }E.\label{eq:36}
\end{align}
\end{lemma}

\begin{proof}
Consider one of the splittings of $M$ into
$M+d_\pm e_j\otimes e_j$ with $j=1$ or $i$, in a cube on which the
Hessian equals $M$. Take a 1-periodic step function with the values
$d_\pm$ on two intervals of the prescribed lengths in each period.
By the splitting identity its mean is zero. Convolving with a smooth
nonnegative periodic mollifier of small support preserves its mean
and its bounds, and changes it only in intervals of arbitrarily small
total length per period. Integrating twice, choosing the first primitive
to have mean zero, gives a smooth periodic function $F$ with this
mollification as its second derivative.

Take $0\le\zeta\le1$ smooth with compact support in the cube and equal
to one on a slightly smaller concentric cube. Put
$\varphi_N(x)=N^{-2}\zeta(x)F(Nx_j)$. Then
$\|\varphi_N\|_{C^1}=O(N^{-1})$ and
\[
 \begin{split}
 D^2\varphi_N={}&\zeta F''(Nx_j)e_j\otimes e_j\\
 &+N^{-1}F'(Nx_j)(D\zeta\otimes e_j+e_j\otimes D\zeta)
       +N^{-2}F(Nx_j)D^2\zeta.
 \end{split}
\]
Adding the first term to $M$ gives a matrix on the splitting segment
since $0$ lies between $d_-$ and $d_+$. By \eqref{eq:33} this compact
segment lies in the open set where \eqref{eq:35} and the strict outer
bounds in \eqref{eq:36} hold. The other two terms tend uniformly to
zero. Hence the required inequalities hold throughout the cube for
all sufficiently large $N$.

On the smaller cube we obtain the exact endpoint matrices on the open
strips where $F''(Nx_j)=d_\pm$ in a neighborhood. On each line parallel
to $e_j$ the two incomplete periods have total length at most $2/N$.
Thus, by first choosing the boundary strip and the mollification scale
small and then taking $N$ large, the proportions of these open sets
can be made arbitrarily close to the prescribed weights.

Apply the first splitting in \eqref{eq:32} on all the cubes of $E$.
Inside the open strips with Hessian $B$ choose finitely many cubes
with pairwise disjoint closures, losing arbitrarily little volume.
This is done by taking the cubes of a fine grid whose closures are
contained in the strips and shrinking them slightly. Apply the second
splitting on these cubes. In the resulting open strips with Hessian
$A'$ choose cubes in the same way and denote their union by $E'$.
The two retained proportions can be made
arbitrarily close to $1-\ell$ and $\theta/(1-\ell)$, respectively.
Since their product tends to $\theta>0$, this gives \eqref{eq:34}.
The second perturbation is supported where the first Hessian equals
$B$, so \eqref{eq:35} and \eqref{eq:36} hold on all of $E$. Taking
the $C^1$ change at each splitting less than $\eta/2$ proves the lemma.
\end{proof}

\subsection{The construction}
We use the parameters of \cite[Section~5]{LYYZ} and let the transverse
index run successively through $2,\ldots,n$.

\begin{proof}[Proof of Theorem~\ref{thm:2}]
For $k\ge k_0$ put
\[
 t_k=\frac{k}{k_0},\qquad s_k=\frac{k+1}{k},\qquad
 \lambda_k=\lambda+\frac{1-\lambda}{k^2},\qquad
 i_k=2+((k-k_0)\bmod(n-1)).
\]
Choose $k_0\ge2$ so large that $1<s_k<\min\{2,\lambda_k^{-1}\}$ for
all $k\ge k_0$. Write $\theta_k=(1-\lambda_ks_k)/(s_k-\lambda_k)$.
Starting with
\[
 u_{k_0}(x)=|x|^2/2,\qquad A_{k_0}=I,\qquad E_{k_0}=\INT([0,1]^n),
\]
we apply Lemma~\ref{lem:6} with $A=A_k$, $s=s_k$, $\lambda'=\lambda_k$,
$i=i_k$ and $\varepsilon=2^{-k}$. Thus
\begin{equation}\label{eq:37}
 \begin{split}
 &u_{k+1}-u_k\in C^\infty_c(E_k),\qquad E_{k+1}\Subset E_k,\\
 &D^2u_{k+1}=A_{k+1}=A'_k\quad\text{on }E_{k+1},\qquad
 \left|\frac{|E_{k+1}|}{\theta_k|E_k|}-1\right|\le2^{-k}.
 \end{split}
\end{equation}
Here $A'_k$ is the last matrix of the table for $A=A_k$. Its first
entry is $s_kt_k=t_{k+1}$, the $i_k$-th entry is divided by $s_k$
and its determinant is one. Hence the hypotheses on the diagonal
entries hold at the next stage.

We first specify the $C^1$ changes. By \eqref{eq:35} each $u_k$ has
positive definite Hessian and agrees with $|x|^2/2$ outside $[0,1]^n$.
Take $c_k>0$ such that $D^2u_k\ge c_k I$ on $\R^n$. In applying
Lemma~\ref{lem:6} we require
\[
 \|u_{k+1}-u_k\|_{C^1(\R^n)}
 \le 2^{-k-6}\min\{1,c_{k_0}/k_0^2,\ldots,c_k/k^2\}.
\]
Thus $u_k-|x|^2/2$ converges in $C^1(\R^n)$ to $u-|x|^2/2$ for some
convex $u\in C^1(\R^n)$. If $|x-y|\ge1/k$, then
\[
 \frac{u_k(x)+u_k(y)}2-u_k\left(\frac{x+y}2\right)
 \ge\frac{c_k}{8}|x-y|^2\ge\frac{c_k}{8k^2}.
\]
Replacing $u_k$ by $u$ changes the left hand side by at most
$2\sum_{j=k}^\infty 2^{-j-6}c_k/k^2=2^{-k-4}c_k/k^2$.
Taking $k$ sufficiently large for each $x\ne y$ proves strict convexity.
Moreover, by \eqref{eq:35} and weak continuity of the Alexandrov
measures, $\lambda\dd x\le\mu_u\le\lambda^{-1}\dd x$ on $\R^n$.

We next estimate $|E_k|$. For $\theta=(1-\lambda's)/(s-\lambda')$
direct differentiation gives
\[
 -s\pd_s\log\theta-\frac{1+\lambda'}{1-\lambda'}
 =\frac{\lambda'(1+\lambda')(s-1)^2}
 {(s-\lambda')(1-\lambda')(1-\lambda's)}.
\]
For $\lambda'=\lambda_k$ and $1\le s\le s_k$ the denominator is
bounded away from zero uniformly in $k$. Integrating with respect to
$\dd s/s$ from $1$ to $s_k$, since $\lambda_k-\lambda=O(k^{-2})$ we get
\[
 -\log\theta_k
 =\frac{1+\lambda_k}{1-\lambda_k}\log s_k+O_\lambda(k^{-3})
 =p^*\log s_k+O_\lambda(k^{-3}).
\]
By \eqref{eq:37} the error in replacing
$\log(|E_{k+1}|/|E_k|)$ by $\log\theta_k$ is $O(2^{-k})$.
Since $\prod_{j=k_0}^{k-1}s_j=t_k$, summation yields
\begin{equation}\label{eq:38}
 C_-t_k^{-p^*}\le |E_k|\le C_+t_k^{-p^*}
\end{equation}
for some $C_-,C_+>0$ independent of $k$.

For $j\ge k$ the difference $u_j-u_k$ is compactly supported in $E_k$.
In particular, $\int_{E_k}\Delta(u_j-u_k)\dd x=0$. Hence
\[
 \begin{split}
 \int_{\R^n}\|D^2u_j-D^2u_k\|\dd x
 &\le\int_{E_k}(\Delta u_j+\Delta u_k)\dd x\\
 &=2|E_k|\tr A_k\le Ct_k^{1-p^*}\longrightarrow0
 \end{split}
\]
by \eqref{eq:38}. Thus $D^2u_k-I$ is a Cauchy sequence in $L^1(\R^n)$.
Since $u_k\to u$ locally uniformly, its limit is $D^2u-I$ as a
distribution. On $E_j\setminus E_{j+1}$ all subsequent Hessians agree
with $D^2u_{j+1}$ by \eqref{eq:37}. Hence $D^2u=D^2u_{j+1}$ a.e.
there. By \eqref{eq:38}, $|\bigcap_k E_k|=0$. Applying
\eqref{eq:36} on these differences of successive sets, we obtain
\[
 \begin{split}
 \|D^2u\|&\ge\lambda t_k/2\quad\text{a.e. on }E_k,\\
 \|D^2u\|&\le2C_\lambda t_k\quad\text{a.e. on }[0,1]^n\setminus E_k.
 \end{split}
\]

For $\tau\ge2C_\lambda$ let $k$ be the first index with
$\lambda t_k/2>\tau$ and $l$ the last index with $2C_\lambda t_l\le\tau$.
Since $t_{j+1}/t_j\le2$, we have $t_k\le4\tau/\lambda$ and
$t_l>\tau/(4C_\lambda)$. By \eqref{eq:38} we obtain \eqref{eq:3}, since
\[
 \begin{aligned}
 C_-(4\tau/\lambda)^{-p^*}
 &\le |E_k|\le|\{x\in[0,1]^n:\|D^2u(x)\|>\tau\}|\\
 &\le |E_l|\le C_+(\tau/(4C_\lambda))^{-p^*}.
 \end{aligned}
\]
The proof of Theorem \ref{thm:2} is completed.
\end{proof}

\vskip5pt
\noindent{\bf AI disclosure.}
The authors relied on ChatGPT assistance in drafting and revising this
manuscript. The authors have thoroughly examined all AI-generated content and
take full responsibility for the entire manuscript.

\end{document}